\documentclass[11pt]{amsart}
\usepackage[T1]{fontenc}

\usepackage{amsmath,amssymb,amsthm,mathtools}
\usepackage[margin=1.15in]{geometry}
\usepackage[hidelinks]{hyperref}

\newtheorem{theorem}{Theorem}[section]
\newtheorem{lemma}[theorem]{Lemma}

\theoremstyle{remark}

\newcommand{\E}{\mathbb E}
\newcommand{\PP}{\mathbb P}
\newcommand{\TV}{\mathrm{TV}}
\newcommand{\ind}{\mathbf 1}
\newcommand{\HH}{\mathcal H}
\newcommand{\kLLY}{\kappa_{\mathrm{LLY}}}

\title[Harmonic functions on graphs with nonnegative Ricci curvature]{Harmonic functions on graphs with nonnegative Ollivier--Ricci curvature}

\author{Shuliang Bai}
\address{Beijing Institute of Mathematical Sciences and Applications,
Beijing, China}
\email{baishuliang@bimsa.cn}
\author{Haoxuan Cheng}
\address{School of Mathematical Sciences, Fudan University,
Shanghai 200433, China}
\email{hxcheng25@m.fudan.edu.cn}
\author{Bobo Hua}
\address{School of Mathematical Sciences, LMNS, Fudan University,
Shanghai 200433, China}
\email{bobohua@fudan.edu.cn}

\date{}

\begin{document}
\begin{abstract}

We establish Liouville-type theorems for bounded-degree unweighted graphs with nonnegative Lin--Lu--Yau curvature (and hence nonnegative Ollivier--Ricci curvature). Specifically, we prove that every positive harmonic function is constant, every harmonic function of sublinear growth is constant, and the space of harmonic functions with polynomial growth of order at most $a, a>0,$ is finite-dimensional. The proofs combine the polynomial volume growth established in our previous work \cite{BCH} with appropriate couplings of random walks.
In particular, our approach does not rely on volume doubling or a Poincaré inequality, whose validity remains an open question.

\end{abstract}
\maketitle

\section{Introduction}
The study of harmonic functions on complete Riemannian manifolds is a classical subject in geometric analysis. In 1975, Yau \cite{Yau} proved that every positive harmonic function on a complete connected Riemannian manifold with nonnegative Ricci curvature is constant. Hence, its Martin boundary is trivial. Cheng and Yau \cite{ChengYau} obtained a local gradient estimate for positive harmonic functions. In particular, a harmonic function of sublinear growth on such a manifold is constant. Cheng \cite{Cheng} also proved a sublinear growth Liouville theorem for harmonic maps into simply connected complete manifolds of nonpositive sectional curvature. %

Let $M$ be a complete connected Riemannian manifold and $o\in M$. For $a\ge0$, let $\HH_a(M)$ be the space of harmonic functions $h$ satisfying $|h(x)|\le C_h(1+d(o,x))^a$ for some constant $C_h$. Yau conjectured that $\HH_a(M)$ is finite-dimensional for every $a$ if $M$ has nonnegative Ricci curvature; see \cite{Yau1993,CM}. Li and Tam \cite{LiTam} studied the case of linear growth. Colding and Minicozzi \cite{CM} proved Yau's conjecture in general. Li \cite{Li} gave a simplified proof based on a mean value inequality. On graphs, Delmotte \cite{Delmotte} established finite dimensionality under volume and Poincar\'e assumptions.

In this paper, we study the corresponding problems for graphs with nonnegative Ollivier--Ricci curvature. This curvature was introduced by Ollivier \cite{Ollivier}, and its limiting version on graphs was introduced by Lin, Lu and Yau \cite{LLY}, called Lin--Lu--Yau curvature; see Section~\ref{sec:prelim} for definition. Jost, M\"unch and Rose \cite{JMR} proved that bounded harmonic functions on graphs with nonnegative Lin--Lu--Yau curvature are constant under bounded geometry assumptions. M\"unch \cite{Munch} obtained quantitative estimates for the heat semigroup and same consequence follows. These results do not immediately apply to unbounded harmonic functions. 
A further difficulty is that it is currently unknown whether nonnegative Lin--Lu--Yau curvature on bounded-degree graphs implies volume doubling or a Poincaré inequality, which plays a central role in establishing Liouville-type properties in the literature.
In this paper, we use instead the uniform polynomial volume growth theorem  \cite{BCH} and coupling arguments for random walks. 

{From the probabilistic viewpoint, Liouville properties are closely related to the asymptotic behavior of random walks. For simple random walk on a Cayley graph of a finitely generated group, Kaimanovich and Vershik \cite{KV} proved that all bounded harmonic functions are constant if and only if the asymptotic entropy vanishes. Lyons and Peres \cite{LP} gave a general account of harmonic functions and random walks on networks. Benjamini, Duminil-Copin, Kozma and Yadin \cite{BDKY} used entropy estimates to prove that on the infinite cluster of supercritical Bernoulli percolation on $\mathbb Z^d$, $d\ge2$, almost surely every harmonic function of sublinear growth is constant. Im et al.\ \cite{ImEtAl} studied how Ollivier--Ricci curvature affects the mean square displacement of a random walk. On finite vertex-transitive graphs of nonnegative curvature, M\"unch and Salez \cite{MS} proved a diffusive lower bound on the mean displacement up to the mixing time (see also \cite{Salez2025}). Hutchcroft and Lopez \cite{HutchcroftLopez} related the isoperimetric profile to the decay in total variation between walks started at adjacent vertices. Brena, Hutchcroft and M\"unch \cite{BHM} proved polynomial volume growth under nonnegative curvature in the vertex-transitive setting.}

{Bordewich and Dyer \cite{BordewichDyer} studied path coupling in the absence of strict contraction in the expected distance. In our basic coupling the distance has nonpositive drift. To make the walks meet sooner, we change measure by increasing the rate of jumps that shorten their distance. For the likelihood ratio under a change of jump rates, see Kipnis and Landim \cite[Appendix~1]{KipnisLandim}. For the use of coupling by change of measure to prove Harnack inequalities for diffusions, see \cite{ArnaudonThalmaierWang,RocknerWang,Wang2018}.}

Let $G=(V,E)$ be a connected, simple, unweighted graph with at least two vertices and $1\le d_x:=\deg(x)\le D$, where $D\ge2$. We write $d(x,y)$ for the graph distance and $B(x,r)=\{y\in V:d(x,y)\le r\}$.  The normalized Laplacian is defined as, $h:V\to\mathbb R,$
\[
 Lh(x)=\frac1{d_x}\sum_{y\sim x}(h(y)-h(x)),
\] which is the generator of the simple random walk on $G.$
A function $h$ is harmonic if $Lh=0$. Since every harmonic function is constant for finite graphs, in the rest of the paper we consider infinite graphs.

We assume throughout that $G$ has nonnegative Lin--Lu--Yau curvature on every edge.

The first result is the following analogue of Yau's Liouville theorem \cite{Yau}.

\begin{theorem}\label{thm:main}
Every positive harmonic function on $G$ is constant.
\end{theorem}

The second result concerns harmonic functions that may change sign, which is analogous to sublinear growth Liouville theorem by Cheng-Yau \cite{ChengYau}. Fix a vertex $o\in V$. 

\begin{theorem}\label{thm:sublinear}
 If $h$ is harmonic on $G$ and
\[
 \lim_{d(o,x)\to\infty}\frac{|h(x)|}{d(o,x)}=0,
\]
then $h$ is constant. More generally, if
\[
 \ell(h):=\limsup_{d(o,x)\to\infty}\frac{|h(x)|}{d(o,x)}<\infty,
\]
then $\operatorname{Lip}(h)\le C_D\ell(h)$, where $\operatorname{Lip}(h)$ is the Lipschitz constant of $h,$ and $C_D$ depends only on $D$.
\end{theorem}

The above result is sharp: on the standard lattice graph $\mathbb Z^d,$ which has zero Lin-Lu-Yau curvature, there are nontrivial linear growth harmonic functions, but no sublinear ones; {see e.g. \cite{Heilbronn49}. }

For $a\ge0$, define the space of harmonic functions of polynomial growth of order at most $a$ as
\[
 \HH_a(G)=\{h:V\to\mathbb R: Lh=0,\ |h(x)|\le C_h(1+d(o,x))^a
 \text{ for some } C_h<\infty\}.
\]
The third result is a discrete analogue of the theorem of Colding and Minicozzi \cite{CM}.

\begin{theorem}\label{thm:finite}
For each $a\ge0$, there exists a constant $C(D,a)<\infty$ such that
\[
 \dim\HH_a(G)\le C(D,a).
\]
\end{theorem}

The proofs rely on two main ingredients: the polynomial volume growth recently established by Bai, Cheng, and Hua \cite{BCH} (see \eqref{eq:volume} below), and the following total variation estimate due to M\"unch \cite{Munch}.
Let $P_t=e^{tL}$ be the heat semigroup associated with the normalized Laplacian $L$, and let $p_t(x,\cdot)$ be the distribution at time $t$
of the continuous-time random walk starting from $x$. Under nonnegative Lin--Lu--Yau curvature, one has
\begin{equation}\label{eq:tv}
 \|p_t(x,\cdot)-p_t(y,\cdot)\|_{\TV}
 \le C_D\frac{d(x,y)}{\sqrt{t}},
 \qquad x,y\in V,\quad t\ge1,
\end{equation}
where
$\|\mu-\nu\|_{\TV}
=\frac12\sum_{z\in V}|\mu(z)-\nu(z)|$ is the total variation distance between two probability measures.

Building on these results, we employ probabilistic coupling methods, following ideas developed by Münch \cite{Munch}, Zhou \cite{Zhou} and others, to establish our Liouville-type theorems. For Theorem~\ref{thm:main}, we first obtain a polynomial bound on ratios of positive harmonic
functions. A small extra drift in the coupling, together with a change of measure, then yields a contradiction if the harmonic function is not constant.
For Theorem~\ref{thm:sublinear}, we use a stopped coupling to obtain a local gradient estimate along
a sequence of suitable radii.
For Theorem~\ref{thm:finite}, we prove a weighted mean value inequality and choose a radius at which both the volume and a Gram determinant grow in a controlled way.

The following are still unknown: Cheng-Yau gradient estimate and volume doubling.  It would also be interesting to determine how $\dim\HH_a(G)$ depends on $a.$

The paper is organized as follows: Section~\ref{sec:prelim} develops the basic and controlled couplings and the heat propagation estimate. Sections~\ref{sec:growth}, \ref{sec:sublinear} and \ref{sec:polynomial} prove the three main results, respectively.

\section{Preliminaries and coupling estimates}\label{sec:prelim}

The transition kernel of the simple random walk is $P(x,y)=\ind_{x\sim y}/d_x$. We write
\[
 L=P-I,\qquad P_t=e^{tL},\qquad p_t(x,y)=P_t(x,y),
\] where $I$ is the identity operator.
The continuous-time random walk has jump rate one. It is reversible with respect to the degree measure $$m(x):=d_x,\ x\in V.$$ Hence,
\begin{equation}\label{eq:rev}
 d_xp_t(x,y)=d_yp_t(y,x).
\end{equation}
For a set $A\subseteq V$, let $m(A)=\sum_{x\in A}m(x)$. For the fixed vertex $o,$ we write the volume of the ball of radius $r>0$ as $$V(r):=m(B(o,r)).$$

For $\alpha\in[0,1]$, let $\mu_x^\alpha=\alpha\delta_x+(1-\alpha)P(x,\cdot)$. For $x\sim y$, the Ollivier--Ricci curvature with idleness $\alpha$ is
\[
 \kappa_\alpha(x,y)=1-W_1(\mu_x^\alpha,\mu_y^\alpha),
\]
where $W_1$ is the Wasserstein distance induced by the graph distance. The Lin--Lu--Yau curvature is defined by
\[
 \kLLY(x,y)=\lim_{\alpha\uparrow1}\frac{\kappa_\alpha(x,y)}{1-\alpha}.
\]
By the idleness formula in \cite{BCLMP}, $\kLLY(x,y)=2\kappa_{1/2}(x,y)$. Set $$Q=\frac12(I+P), \ \mathrm{and}\ Q_x=Q(x,\cdot),\ x\in V.$$ For any shortest path $x=x_0\sim x_1\sim\cdots\sim x_n=y$, the idleness formula gives $W_1(Q_{x_i},Q_{x_{i+1}})\le1$. Summing over the path by the triangle inequality for $W_1$ gives
\begin{equation}\label{eq:W1}
 W_1(Q_x,Q_y)\le d(x,y),\qquad x,y\in V.
\end{equation}

The following polynomial volume growth on $G$ is proved in \cite{BCH}: there is a constant $C_D$ such that
\begin{equation}\label{eq:volume}
 m(B(x,r))\le C_D(1+r)^N,\qquad x\in V,\quad r\ge0,
 \qquad N=\lfloor 3D/2\rfloor-2.
\end{equation}
The precise value of $N$ is not needed below. In the proofs we retain $N$ in the dependence of the constants. Since $N$ is determined by $D$, the final bounds depend only on $D$ (and on $a$ in Theorem~\ref{thm:finite}). Constants denoted by $c,C$ may change from line to line.

\subsection{A coupling of random walks}
We construct a coupling in which the distance has nonpositive drift and, away from the diagonal, has a uniformly positive rate of decreasing by one. The latter property is important: a nonnegative supermartingale need not reach zero. Our construction is related to the optimal transport plans of M\"unch \cite{Munch} and, more specifically, the prescribed-jump construction of Zhou \cite[Lemma~5.3 and Proposition~5.4]{Zhou}. We give the details because the rate of this particular jump is needed for the change of measure below.

Put $K=(I+Q)/2=3I/4+P/4$. For any distinct $x,y$, fix a neighbor $y^-=y^-(x,y)$ of $y$ on a shortest path from $y$ to $x$. We first construct a suitable optimal transport plan for the more lazy kernel $K;$ see Zhou \cite{Zhou}.

\begin{lemma}\label{lem:base}
For each $x\ne y$ there exists an optimal coupling $\pi_{x,y}$ of $K(x,\cdot)$ and $K(y,\cdot)$ such that
\[
 \sum_{u,v}d(u,v)\pi_{x,y}(u,v)\le d(x,y),\qquad
 \pi_{x,y}(x,y^-)=\frac1{4d_y}.
\]
\end{lemma}
\begin{proof}
Since two measures $Q_x,Q_y$ have finite support, there are optimal coupling between them.
Mixing an optimal coupling of $Q_x,Q_y$ with the unit mass at $(x,y)$, with weights $1/2,1/2$, gives a coupling of $K_x,K_y$. Its cost is at most $d(x,y)$ by \eqref{eq:W1}. In particular, $W_1(K_x,K_y)\le d(x,y)$.

Take any optimal coupling $\pi$ of $K_x,K_y$. The row at $x$ and the column at $y$ both have mass $3/4$, hence
\[
 \pi(x,y)\ge K(x,x)+K(y,y)-1=\frac12.
\]
The column at $y^-$ has total mass $K(y,y^-)=1/(4d_y)$. Write $a_u=\pi(u,y^-)$ for $u\ne x$ and $a=\sum_{u\ne x}a_u$. Thus $0\le a\le1/(4d_y)\le1/4$. Define a new plan by the following changes, leaving all other entries fixed:
\begin{align*}
 \pi'(x,y)&=\pi(x,y)-a,&\pi'(x,y^-)&=\pi(x,y^-)+a,\\
 \pi'(u,y^-)&=0,&\pi'(u,y)&=\pi(u,y)+a_u\quad(u\ne x).
\end{align*}
All entries are nonnegative. In each affected row and each affected column the total mass is unchanged. Moreover, using $d(x,y^-)=d(x,y)-1$ and $d(u,y)\le d(u,y^-)+1$, we obtain
\begin{align*}
 \sum_{u,v}d(u,v)(\pi'-\pi)(u,v)
 &=\sum_{u\ne x}a_u[d(x,y^-)+d(u,y)-d(x,y)-d(u,y^-)]\\
 &\le0.
\end{align*}
Since $\pi$ is already optimal, $\pi'$ must also be optimal. Its entry at $(x,y^-)$ is precisely the entire column mass $1/(4d_y)$. Take $\pi_{x,y}=\pi'$.
\end{proof}

\paragraph{Construction of the basic coupling.}
For $x=y$, set $\pi_{x,x}(u,v)=K(x,u)\ind_{\{u=v\}}$. Fix one of the plans above at each ordered pair of vertices. Define the generator on the product graph $V\times V$ by
\[
 \mathcal A_0F(x,y)=4\sum_{u,v}\pi_{x,y}(u,v)[F(u,v)-F(x,y)].
\]
Equivalently, at the arrival times of a Poisson clock of rate $4$, sample a new ordered pair from $\pi_{x,y}$ when the current state is $(x,y)$. A sampled pair equal to the current state causes no actual jump. This construction gives a nonexplosive continuous-time Markov chain on $V\times V$, with off-diagonal jump rates
\[
 q_0((x,y),(u,v))=4\pi_{x,y}(u,v),\qquad (u,v)\ne(x,y).
\]
For $F(x,y)=f(x)$, the first marginal identity gives
\[
 \mathcal A_0F(x,y)=4\sum_u K(x,u)[f(u)-f(x)]=Lf(x).
\]
The same calculation for $F(x,y)=f(y)$ gives $Lf(y)$. Consequently each coordinate is the rate-one continuous-time random walk, even with respect to the joint filtration. For the distance function $d$ on $V\times V$, optimality and the cost bound give
\[
 \mathcal A_0d(x,y)=4\left(\sum_{u,v}\pi_{x,y}(u,v)d(u,v)-d(x,y)\right)\le0.
\]
Every actual jump moves either coordinate by at most one edge, so the distance changes by at most two. For $x\ne y$, the distinguished jump $(x,y)\to(x,y^-)$ has rate
\[
 q_g(x,y):=q_0((x,y),(x,y^-))=1/d_y\ge1/D.
\]
In particular the distance decreases by exactly one on this jump. The total rate is at most $4$. The diagonal $\{(z,z):z\in V\}$ is an absorbing set: on it the two coordinates make synchronous jumps at rate one, rather than staying at a fixed vertex.

Throughout, $\PP^0_{x,y}$ and $\E^0_{x,y}$ denote the law and expectation for this coupling started from $(x,y)$. Write $U_t=(X_t,Y_t)$, $d_t=d(X_t,Y_t)$, $d_0=d(x,y)$, and let $(\mathcal F_t)$ be the natural filtration of the pair. The meeting time is
\[
 \tau=\inf\{t\ge0:X_t=Y_t\}=\inf\{t\ge0:d_t=0\},
\]
with the convention $\inf\varnothing=\infty$. By the absorbing diagonal, $\{\tau>t\}=\{d_t>0\}$.

\begin{lemma}[Distance tails and meeting time]
\label{lem:tv}
There exist constants $c,C>0$ depending only on $D$
such that
\begin{equation}\label{eq:dtail}
 \PP^0_{x,y}(d_t>d_0+u)
 \le \exp\left[-c\min\left\{\frac{u^2}{t},u\right\}\right],
 \qquad t>0,\quad u>0.
\end{equation}
Moreover, the coupling constructed above satisfies
\[
 \PP^0_{x,y}(\tau>t)
 \le C\frac{d(x,y)}{\sqrt{t}},
 \qquad t\ge1.
\]
\end{lemma}

\begin{proof}
We first prove \eqref{eq:dtail}.
If $|z|\le2$ and $0\le\theta\le1$,
Taylor's formula gives
\[
 e^{\theta z}-1
 \le\theta z+2e^2\theta^2.
\]
At a state $(x,y)$, write
$\nabla_{(x,y),(u,v)} d=d(u,v)-d(x,y)$ for the increment
to a new state $(u,v)$. Then
\begin{align*}
 &e^{-\theta d(x,y)}
 \mathcal A_0 e^{\theta d}(x,y)\\
 &\quad=
 \sum_{(u,v)\ne(x,y)}
 q_0((x,y),(u,v))(e^{\theta\nabla_{(x,y),(u,v)} d}-1)\\
 &\quad\le
 \theta\mathcal A_0d(x,y)+8e^2\theta^2\\
 &\quad\le C_0\theta^2.
\end{align*}
We may take $C_0=10e^2$, which also works for
the controlled chain below whose rate is at most $5$.

Applying Dynkin's formula, first with an additional
stopping at the $n$th actual jump, shows that
\[
 \exp\left(\theta(d_t-d_0)-C_0\theta^2t\right)
\]
is a nonnegative local supermartingale.
By Fatou's lemma it is a supermartingale.
Consequently,
\[
 \PP^0_{x,y}(d_t>d_0+u)
 \le\exp(-\theta u+C_0\theta^2t).
\]
If $u\le2C_0t$, we take
$\theta=u/(2C_0t)$ to obtain
\[
 \PP^0_{x,y}(d_t>d_0+u)
 \le \exp\left(-\frac{u^2}{4C_0t}\right).
\]
Otherwise, we take $\theta=1$, obtaining
\[
 \PP^0_{x,y}(d_t>d_0+u)\le e^{-u/2}.
\]
This proves \eqref{eq:dtail}.

We next prove the meeting-time estimate.
Although the total variation estimate \eqref{eq:tv}
is known by M\"unch \cite{Munch}, we need an estimate
for the meeting time of our particular coupling
in Section~\ref{sec:sublinear}.

The case $d_0=0$ is immediate.
For an integer $R>d_0>0$, put
\[
 S=\inf\{s\ge0:d_s\ge R\}.
\]
Since $\mathcal A_0d\le0$ and the jump sizes and
jump rates are bounded, $d_t$ is an integrable
nonnegative supermartingale.
Optional stopping at $S\wedge\tau\wedge t$ gives
\[
 R\PP^0_{x,y}(S<\tau,\ S\le t)\le d_0.
\]
Letting $t\to\infty$, we obtain
\[
 \PP^0_{x,y}(S<\tau)\le\frac{d_0}{R}.
\]

To estimate the time spent before reaching either
boundary, take
\[
 g(s)=s(2R+4-s).
\]
Its exact increment is
\[
 g(s+z)-g(s)=(2R+4-2s)z-z^2.
\]
Thus, for $0<d<R$,
\begin{align*}
 \mathcal A_0g(d)
 &=(2R+4-2d)\mathcal A_0d\\
 &\quad-
 \sum_{(u,v)\ne(x,y)}
 q_0((x,y),(u,v))(\nabla_{(x,y),(u,v)} d)^2\\
 &\le-\frac1D.
\end{align*}
Here the first term is nonpositive, and the
distinguished jump contributes at least $1/D$
to the sum.

Put $\sigma=S\wedge\tau$.
The stopped distance lies in $[0,R+2]$,
including the possible overshoot at $S$,
and $g$ is nonnegative on this interval.
Dynkin's formula for the stopped chain gives
\[
 0\le\E^0_{x,y}g(d_{t\wedge\sigma})
 \le g(d_0)-D^{-1}\E^0_{x,y}(t\wedge\sigma).
\]
By monotone convergence,
\[
 \E^0_{x,y}\sigma
 \le Dg(d_0)\le C_D R d_0.
\]
On $\{\tau>t\}$, either $S<\tau$ or $\sigma>t$.
Hence Markov's inequality gives
\[
 \PP^0_{x,y}(\tau>t)
 \le\frac{d_0}{R}+\frac{C_D R d_0}{t}.
\]
For $t\ge1$, take $R=\lceil\sqrt{t}\rceil$
if $d_0<R$.
If $d_0\ge R$, use the trivial bound
\[
 \PP^0_{x,y}(\tau>t)\le1
 \le\frac{d_0}{\sqrt{t}}.
\]
In both cases, we obtain
\[
 \PP^0_{x,y}(\tau>t)
 \le C\frac{d(x,y)}{\sqrt{t}},
\]
as desired.
\end{proof}

\subsection{A controlled coupling}
The basic coupling has nonpositive distance drift, but the bound above for its meeting time is only polynomial. Following the geodesic-drift idea in \cite[Section~5]{Zhou}, we modify the coupling so that the second walk has an additional tendency to move towards the first. The first walk is left unchanged. Here we use a constant control rate and a second-moment estimate for the likelihood ratio, so that the cost of forcing the walks to meet can be quantified by a change of measure.

For $0<\lambda\le1$, define the generator
\[
 \mathcal A_\lambda F(x,y)=\mathcal A_0F(x,y)
 +\lambda\ind_{\{x\ne y\}}[F(x,y^-)-F(x,y)],
\]
where the additional term is understood to be zero on the diagonal. Probabilistically, one can add an independent rate-$\lambda$ Poisson clock to the construction of $\mathcal A_0$. At an arrival of this clock before meeting, only the second coordinate moves, by one edge towards the current first coordinate. After meeting the extra clock has no effect. The total jump rate is at most $5$, and the first coordinate still has generator $L$. The second coordinate need not be a simple random walk before meeting: its generator on functions of $y$ has the additional term $\lambda[f(y^-)-f(y)]$.

We use $\PP^\lambda_{x,y},\E^\lambda_{x,y}$ for the path law and expectation of this new chain on the same canonical path space as the basic chain, with the same initial state. All path notation, in particular $\tau$ and $\mathcal F_t$, has the same meaning under both laws. The diagonal is absorbing for both chains.

\begin{lemma}[Meeting under the controlled law]\label{lem:control}
There exist absolute constants $c_1,C_1>0$ such that for $0<\lambda\le1$ and $T>0$,
\begin{equation}\label{eq:meeting}
 \PP^\lambda_{x,y}(\tau>T)\le\exp(C_1\lambda d_0-c_1\lambda^2T).
\end{equation}
\end{lemma}
\begin{proof}
At every off-diagonal state, the added jump decreases $d$ by exactly one. Thus $\mathcal A_\lambda d\le-\lambda$. The Taylor calculation in Lemma~\ref{lem:tv}, using the rate bound $5$, gives for $d>0$,
\[
 \mathcal A_\lambda e^{\theta d}\le e^{\theta d}(-\lambda\theta+C_0\theta^2),\qquad 0\le\theta\le1.
\]
Take $\theta=\lambda/(2C_0)$ and $\gamma=\lambda^2/(4C_0)$, so the right-hand side is $-\gamma e^{\theta d}$. The stopped process
\[
 M_t=\exp\bigl(\gamma(t\wedge\tau)+\theta d_{t\wedge\tau}\bigr)
\]
is a nonnegative supermartingale. To justify this assertion for the unbounded function $e^{\theta d}$, one
first stops when $d$ reaches a finite threshold, applies the generator inequality on the stopped
process, and then uses nonexplosion and Fatou's lemma.

In particular $\E^\lambda M_T\le e^{\theta d_0}$. On $\{\tau>T\}$ we have $M_T\ge e^{\gamma T}$. Markov's inequality proves \eqref{eq:meeting} with $C_1=1/(2C_0)$ and $c_1=1/(4C_0)$.
\end{proof}

\begin{lemma}[Likelihood ratio and its second moment]\label{lem:likelihood}
For every $T>0$ and $0<\lambda\le1$, the restriction of $\PP^\lambda_{x,y}$ to $\mathcal F_T$ is absolutely continuous with respect to the corresponding restriction of $\PP^0_{x,y}$. Its density $Z_T$ satisfies
\begin{equation}\label{eq:rn}
 Z_T=\frac{\mathrm{d}\PP^\lambda_{x,y}}{\mathrm{d}\PP^0_{x,y}}\Big|_{\mathcal F_T},\qquad
 \E^0_{x,y} Z_T^2\le e^{D\lambda^2T}.
\end{equation}
\end{lemma}
\begin{proof}
{
Fix $0\le t\le T$. The two chains start at the same pair and have the same possible jumps. Their bounded total rates ensure that they make finitely many jumps almost surely up to $t$. Their densities in the jump times and successive states are positive on the same set. Thus
\[
 \PP^\lambda_{x,y}\big|_{\mathcal F_t}\ll
 \PP^0_{x,y}\big|_{\mathcal F_t}.
\]
Write $Z_t$ for this likelihood ratio.

By the path likelihood ratio formula, each distinguished jump contributes a factor $1+\lambda/q_g$ evaluated just before the jump. All other jump factors cancel. The total rate is increased by $\lambda$ for the time $t\wedge\tau$ spent before meeting, so the ratio of the holding-time factors is $e^{-\lambda(t\wedge\tau)}$. Let $N_t^g$ count the distinguished jumps up to $t$, and let $s_i$ be the time of the $i$th distinguished jump. Multiplying the factors gives
\[
 Z_t=e^{-\lambda(t\wedge\tau)}
 \prod_{i=1}^{N_t^g}\left(1+\frac{\lambda}{q_g(U_{s_i-})}\right).
\] This formula has been obtained by Zhou \cite[(5.4)]{Zhou}.
A distinguished jump at $\tau$ is included if $\tau\le t$.

Squaring the likelihood ratio gives
\[
 Z_t^2=e^{-2\lambda(t\wedge\tau)}
 \prod_{i=1}^{N_t^g}\left(1+\frac{\lambda}{q_g(U_{s_i-})}\right)^2,
 \qquad 0\le t\le T.
\]
Between jumps the exponential factor contributes the derivative $-2\lambda Z_s^2$ up to $\tau$. At a distinguished jump $s_i$, the corresponding factor multiplies $Z_{s_i-}^2$. Integrating the continuous change and adding the jump increments gives
\[
 Z_t^2=1-2\lambda\int_0^{t\wedge\tau}Z_s^2\,\mathrm ds
 +\sum_{i=1}^{N_t^g}Z_{s_i-}^2
 \left[\left(1+\frac{\lambda}{q_g(U_{s_i-})}\right)^2-1\right].
\]
If $J_t$ is the number of actual jumps up to $t$, then $Z_s^2\le(1+D)^{2J_t}$ for $s\le t$. Under $\PP^0$, $J_t$ is bounded by the number of rings of the rate-$4$ Poisson clock, so all the terms have finite expectations.

We now take $\E^0$. The compensator formula gives the expected jump sum as the expectation of the time integral of the jump increment times its basic rate $q_g(U_{s-})$. This rate is zero after meeting, so the integral ends at $t\wedge\tau$. The jump times have Lebesgue measure zero, so we may use $U_s$ and $Z_s$ in the integral. Thus
\begin{align*}
 \E^0 Z_t^2
 &=1+\E^0\int_0^{t\wedge\tau}Z_s^2
 \left[-2\lambda+q_g(U_s)
 \left(\left(1+\frac{\lambda}{q_g(U_s)}\right)^2-1\right)\right]\mathrm ds\\
 &=1+\lambda^2\E^0\int_0^{t\wedge\tau}\frac{Z_s^2}{q_g(U_s)}\,\mathrm ds\\
 &\le 1+D\lambda^2\int_0^t\E^0 Z_s^2\,\mathrm ds,
\end{align*}
where the last step uses $q_g(U_s)\ge 1/D$ for $s<\tau$. Gr\"onwall's inequality gives $\E^0 Z_T^2\le e^{D\lambda^2T}$.}
\end{proof}

The density also gives, for any nonnegative $\mathcal F_T$-measurable random variable $H$,
\[
 \E^\lambda H=\E^0(Z_TH)\le e^{D\lambda^2T/2}(\E^0 H^2)^{1/2}.
\]
The same formula holds when the two chains have the same random initial law, by conditioning on the initial pair. All constants above are uniform in that pair.

\subsection{Heat propagation}
\begin{lemma}[Davies--Gaffney--Grigor'yan estimate]\label{lem:dg}
Let $A,B$ be nonempty finite sets. Write $s=d(A,B)=\min_{x\in A,y\in B}d(x,y)$. For $t>0$,
\begin{equation}\label{eq:dg}
\langle\ind_A,P_t\ind_B\rangle_m\le
\sqrt{m(A)m(B)}\exp[-c\min(s^2/t,s)]
\end{equation}
where $c>0$ is an absolute constant.
\end{lemma}
\begin{proof}
We apply the sharp Davies--Gaffney--Grigor'yan lemma of Bauer, Hua and Yau \cite[Theorem~1.1 and Corollary~1.1]{BHYDGG}. In their notation take the edge weights to be $1$ on edges and $0$ elsewhere, and the vertex measure to be $m(x)=d_x$. The intrinsic metric condition holds for the ordinary graph distance because
\[
 \sum_{y\sim x}d(x,y)^2=d_x=m(x).
\]
The jump size of this metric is one and their graph Laplacian is precisely $L$. The bounded jump rates ensure that the minimal heat semigroup is $P_t$. Their heat kernel is a density with respect to $m$, namely $p_t(x,y)/m(y)$ in our notation, so the double sum in their Corollary~1.1 agrees with the inner product in \eqref{eq:dg}. Applying their functional estimate to $\ind_A,\ind_B$ (or using self-adjointness to exchange their roles) and discarding the nonpositive spectral term in the exponent gives
\[
 \langle\ind_A,P_t\ind_B\rangle_m\le\sqrt{m(A)m(B)}e^{-\zeta_1(t,s)},
 \qquad \zeta_1(t,s)=s\operatorname{arsinh}(s/t)-\sqrt{t^2+s^2}+t.
\]
Here $\|\ind_A\|_{2,m}=\sqrt{m(A)}$, and similarly for $B$. Equivalently,
\[
 \zeta_1(t,s)=\sup_{\theta\ge0}\{\theta s-t(\cosh\theta-1)\},
\]
as is seen by differentiating with respect to $\theta$; the maximum occurs at $\operatorname{arsinh}(s/t)$. For $0\le\theta\le1$, $\cosh\theta-1\le\theta^2$. If $s\le2t$, take $\theta=s/(2t)$ to obtain $\zeta_1(t,s)\ge s^2/(4t)$. If $s>2t$, take $\theta=1$ to obtain $\zeta_1(t,s)\ge s-t\ge s/2$. This proves \eqref{eq:dg}, for example with $c=1/4$. The estimate is also immediate if $s=0$.
\end{proof}

\section{Positive harmonic functions}\label{sec:growth}

\begin{lemma}\label{lem:invariant}
Let $h:V\to(0,\infty)$ satisfy $Lh=0$. Then $P_th=h$ for every $t\ge0$. Moreover, the Doob transform
\begin{equation}\label{eq:doob}
 P^h(x,z)=P(x,z)\frac{h(z)}{h(x)}
\end{equation}
is a Markov kernel, and its continuous-time transition probabilities are
\begin{equation}\label{eq:doobheat}
 p_t^h(x,z)=p_t(x,z)\frac{h(z)}{h(x)}.
\end{equation}
\end{lemma}
\begin{proof}
The harmonicity equation is $Ph=h$. By induction, $P^nh=h$ for each nonnegative integer $n$. Nonnegativity and the Poisson expansion imply
\[
P_th(x)=e^{tL}h(x)=e^{-t}\sum_{n=0}^\infty\frac{t^n}{n!}P^nh(x)=h(x).
\]
In particular, all the expectations are finite; no boundedness of $h$ is assumed. The row sums of $P^h$ equal one by $Ph=h$. The identity $(P^h)^n(x,z)=P^n(x,z)h(z)/h(x)$ follows by multiplication of the kernels, which proves \eqref{eq:doobheat}. The transformed continuous-time walk also has total jump rate one.
\end{proof}

The total variation estimate gives overlap of the two heat distributions at a time comparable to the square of the initial distance. By reversibility this overlap yields a lower bound on a transition probability, which in turn bounds ratios of positive harmonic functions without any growth assumption.

\begin{lemma}[Polynomial ratio bound]\label{lem:ratio}
There is a constant $C$ such that every positive harmonic function satisfies
\begin{equation}\label{eq:ratio}
 \frac{h(y)}{h(x)}\le C(1+d(x,y))^{2N},\qquad x,y\in V.
\end{equation}
\end{lemma}
\begin{proof}
Set $r=d(x,y)$ and $s=A(1+r)^2$, where $A$ is sufficiently large. Choose $A\ge1$ so large that $C_D/\sqrt A\le1/4$. Since $r/\sqrt{s}\le1/\sqrt A$, \eqref{eq:tv} and the identity $\sum_z\min(p(z),q(z))=1-\|p-q\|_{\TV}$ for probability distributions give
\[
 \sum_z\min\{p_s(x,z),p_s(y,z)\}\ge\frac34.
\]
The number of jumps up to time $s$ is Poisson with mean $s$. By Markov's inequality,
\[
 \sum_{z\notin B(x,\lceil4s\rceil)}p_s(x,z)\le\frac14.
\]
Writing $U=B(x,\lceil4s\rceil)$, we therefore have
\[
 \sum_{z\in U}\min\{p_s(x,z),p_s(y,z)\}\ge\frac12.
\]
By \eqref{eq:rev}, the semigroup property, and Cauchy--Schwarz,
\begin{align*}
 p_{2s}(x,y)
 &=\sum_z\frac{d_y}{d_z}p_s(x,z)p_s(y,z)\\
 &\ge \frac1D\sum_{z\in U}p_s(x,z)p_s(y,z)\\
 &\ge \frac1{D|U|}\left(\sum_{z\in U}\min\{p_s(x,z),p_s(y,z)\}\right)^2\\
 &\ge \frac1{4D|U|}\ge c(1+r)^{-2N},
\end{align*}
In the Cauchy--Schwarz step we used $p_s(x,z)p_s(y,z)\ge\min\{p_s(x,z),p_s(y,z)\}^2$. The last inequality follows from $|U|\le C_D(1+\lceil4s\rceil)^N\le C'(1+r)^{2N}$, by \eqref{eq:volume}. By Lemma~\ref{lem:invariant}, $$h(x)=P_{2s}h(x)\ge p_{2s}(x,y)h(y).$$ The assertion follows.
\end{proof}

\begin{lemma}[Uniform tail bound for the Doob transform]\label{lem:tail}
There exist constants $A,t_0<\infty$ such that for every positive harmonic function $h$, every $x\in V$ and every $t\ge t_0$,
\begin{equation}\label{eq:tail}
 \PP_x^h\left(d(x,X_t)>A\sqrt{t\log(2+t)}\right)\le\frac18.
\end{equation}
\end{lemma}
\begin{proof}
The Carne--Varopoulos estimate \cite{Carne,Varopoulos} for the reversible simple random walk gives, for $n\ge1$,
\[
 P^n(x,z)\le2\sqrt{\frac{d_z}{d_x}}\exp\left(-\frac{d(x,z)^2}{2n}\right).
\]
Combining this with Lemma~\ref{lem:ratio} and \eqref{eq:doob}, we obtain
\[
 (P^h)^n(x,z)\le C(1+d(x,z))^{2N}
 \exp\left(-\frac{d(x,z)^2}{2n}\right).
\]
Fix $t\ge1$ and $R>0$. For $1\le n\le2t$, the support is contained in $B(x,2t)$. By \eqref{eq:volume},
\[
 \sum_{d(x,z)>R}(P^h)^n(x,z)
 \le C(1+t)^{3N}e^{-R^2/(4t)}.
\]
For $n=0$ the left-hand side is zero. Indeed, the polynomial factor is at most $C(1+t)^{2N}$ on $B(x,2t)$ and the number of vertices there is at most $C(1+t)^N$. By Lemma~\ref{lem:invariant} the Doob kernel is Markov, so the contribution of the Poisson terms with $n>2t$ is bounded by the Poisson tail alone. Thus, for some $c>0$,
\[
 \PP_x^h(d(x,X_t)>R)
 \le C(1+t)^{3N}e^{-R^2/(4t)}+e^{-ct}.
\]
Choose $R=A\sqrt{t\log(2+t)}$ with $A^2/4>3N+1$. The first term then tends to zero as $t\to\infty$; choose $t_0$ sufficiently large. The right-hand side is at most $1/8$ for all $t\ge t_0$.
\end{proof}

Fix the root $o$ and normalize $h(o)=1$. Define the nondecreasing function
\[
 M(r)=\max_{z\in B(o,r)}h(z),\qquad r\ge0.
\]
All balls are finite, so these maxima exist. Choose a fixed constant $C_R$ sufficiently large and put
\begin{equation}\label{eq:R}
 R(r)=C_Rr\sqrt{\log(2+r)},\qquad r\ge2.
\end{equation}
By Lemma~\ref{lem:tail}, the triangle inequality, and \eqref{eq:doobheat}, for every sufficiently large $r$ and every $x\in B(o,r)$,
\begin{equation}\label{eq:weightedtail}
 \E_x\left[h(X_{r^2})\ind_{\{X_{r^2}\notin B(o,R(r))\}}\right]
 \le\frac18h(x).
\end{equation}
Indeed, $R(r)-r\ge A\sqrt{r^2\log(2+r^2)}$ for such a choice of $C_R$.

\begin{lemma}\label{lem:lower}
Suppose in addition that $\inf_V h=0$. There is a constant $c_{h,o}>0$ such that, for all sufficiently large $r$,
\begin{equation}\label{eq:lower}
 M(r)\ge c_{h,o}\frac{r}{\sqrt{\log(2+r)}}.
\end{equation}
\end{lemma}
\begin{proof}
Choose $w\in V$ with $h(w)\le1/4$. Set $T=r^2$ and $f_r=h\ind_{B(o,R(r))}$. By \eqref{eq:weightedtail} and $P_Th=h$,
\[
 P_Tf_r(o)\ge\frac78,\qquad P_Tf_r(w)\le h(w)\le\frac14.
\]
For $0\le f\le C$, the definition of total variation yields $|\sum_z f(z)(p(z)-q(z))|\le C\|p-q\|_{\TV}$, by summing separately over the positive and negative parts of $p-q$. Since $0\le f_r\le M(R(r))$, \eqref{eq:tv} implies
\[
 \frac58\le P_Tf_r(o)-P_Tf_r(w)
 \le C_D\frac{d(o,w)}r M(R(r)).
\]
Therefore $M(R(r))\ge c_{h,o}r$. For sufficiently large $s$, taking $r=a s/\sqrt{\log(2+s)}$ with a fixed sufficiently small $a>0$ ensures $R(r)\le s$. Monotonicity of $M$ yields \eqref{eq:lower}.
\end{proof}

\begin{lemma}[Good growth scales]\label{lem:scales}
There exist constants $C,K<\infty$ and a sequence $r_j\to\infty$ such that
\begin{equation}\label{eq:goodscale}
 M(R(r_j))\le C(\log r_j)^K M(r_j).
\end{equation}
\end{lemma}
\begin{proof}
By Lemma~\ref{lem:ratio} and $h(o)=1$, $1\le M(r)\le C(1+r)^{2N}$. Put $b_i=\log M(2^i)$ for $i\ge0$. Then $b_i$ is nonnegative, nondecreasing, and $b_i\le C(1+i)$.

For each sufficiently large integer $n$, choose an integer $k_n=O(\log n)$ such that $R(2^i)\le2^{i+k_n}$ for all $n\le i\le2n$. For example, since $R(2^i)/2^i=C_R\sqrt{\log(2+2^i)}\le C\sqrt n$ on this interval, we may take $k_n=\lceil\log_2(C\sqrt n)\rceil$ after increasing $C$. By monotonicity,
\[
 \sum_{i=n}^{2n}(b_{i+k_n}-b_i)
 \le k_n(b_{2n+k_n}-b_n)\le Cn\log n.
\]
The first inequality follows by writing each difference as a sum of successive nonnegative increments, each of which appears at most $k_n$ times. Consequently some $i\in[n,2n]$ satisfies $b_{i+k_n}-b_i\le C\log n$. Taking $r=2^i$ gives
\[
 \log\frac{M(R(r))}{M(r)}\le C\log n\le K\log\log r+C.
\]
Choosing one such $i$ for each $n$ and extracting an increasing sequence of radii proves the lemma.
\end{proof}

\begin{proof}[Proof of Theorem~\ref{thm:main}]
Suppose, to the contrary, that $h>0$ is nonconstant and harmonic. Fix $o\in V.$ Without loss of generality, we may assume
\[
 \inf_V h=0,\qquad h(o)=1,
\] via  replacing $h$ by $(h-\inf_V h)/(h(o)-\inf_V h).$

Let $M(r)$ and $R(r)$ be as in Section~\ref{sec:growth}. Choose radii $r\to\infty$ along the sequence in Lemma~\ref{lem:scales}, so that
\begin{equation}\label{eq:good-again}
 M(R(r))\le C(\log r)^K M(r).
\end{equation}
For each such radius choose $x\in B(o,r)$ with $h(x)=M(r)$, and set
\[
 T=r^2,\qquad a=B\sqrt{\log\log r},\qquad \lambda=\frac{a}{r},
\]
where $B>0$ is fixed and sufficiently large that $c_1B^2/2>K+2$, with $c_1$ as in Lemma~\ref{lem:control}. For large $r$, $a\le r$ and $C_1a\le c_1a^2/2$. Use the basic and controlled couplings starting at $(x,o)$, and suppress the initial subscripts in their laws and expectations. Since $d_0=d(x,o)\le r$, the exponent in \eqref{eq:meeting} satisfies
\[
 C_1\lambda d_0-c_1\lambda^2T\le C_1a-c_1a^2\le -c_1a^2/2.
\]
Thus the nonmeeting probability is at most $(\log r)^{-c_1B^2/2}$, while the second-moment cost is only a power of $\log r$.

Under $\PP^\lambda$, the first marginal is the original walk, so Lemma~\ref{lem:invariant} gives $\E^\lambda h(X_T)=M(r)$. By \eqref{eq:weightedtail},
\begin{equation}\label{eq:outmass}
 \E^\lambda\big[h(X_T)\ind_{\{X_T\notin B(o,R(r))\}}\big]\le\tfrac18 M(r).
\end{equation}
By \eqref{eq:meeting} and \eqref{eq:good-again},
\begin{align*}
 \E^\lambda\big[h(X_T)\ind_{\{\tau>T,\ X_T\in B(o,R(r))\}}\big]
 &\le M(R(r))e^{-c_1a^2/2}\\
 &\le C M(r)(\log r)^{K-c_1B^2/2}\le\tfrac18 M(r)
\end{align*}
for all sufficiently large radii in the chosen sequence. Consequently, with
\[
 A_r=\{\tau\le T,\ X_T\in B(o,R(r))\},
\]
we have $\E^\lambda[h(X_T)\ind_{A_r}]\ge\frac34 M(r)$.

The two particles coincide at time $T$ on $A_r$, since the coupling is synchronous after meeting. The change-of-measure formula and Cauchy--Schwarz yield
\begin{align}
 \tfrac34 M(r)
 &\le\E^\lambda[h(Y_T)\ind_{A_r}]
 =\E^0[Z_T h(Y_T)\ind_{A_r}]\notag\\
 &\le (\E^0 Z_T^2)^{1/2}\big(\E^0[h(Y_T)^2\ind_{A_r}]\big)^{1/2}.\label{eq:CS}
\end{align}
Under the basic law, $Y$ is an original random walk starting at $o$, so $\E^0h(Y_T)=1$. Moreover, on $A_r$ we have $Y_T=X_T\in B(o,R(r))$ under both laws. It follows that
\[
 \E^0[h(Y_T)^2\ind_{A_r}]\le M(R(r))\E^0h(Y_T)=M(R(r)).
\]
By Lemma~\ref{lem:likelihood},
\[
 \E^0 Z_T^2\le e^{D\lambda^2T}=(\log r)^{DB^2}.
\]
Substituting these two bounds into \eqref{eq:CS}, then squaring and using \eqref{eq:good-again}, gives
\[
 M(r)^2\le \frac{16}{9}(\log r)^{DB^2} M(R(r))
 \le C(\log r)^{DB^2+K} M(r).
\]
Since $M(r)>0$, we deduce
\begin{equation}\label{eq:upper-final}
 M(r)\le C(\log r)^{DB^2+K}
\end{equation}
along the sequence of good radii tending to infinity.

On the other hand, Lemma~\ref{lem:lower} gives, for the normalized $h$ and every sufficiently large $r$,
\[
 M(r)\ge c_{h,o}\frac{r}{\sqrt{\log(2+r)}}.
\]
This contradicts \eqref{eq:upper-final}. Therefore every positive harmonic function is constant.
\end{proof}

\section{Harmonic functions of sublinear growth}\label{sec:sublinear}
\subsection{Scales with two-sided volume control}
We first choose radii at which volume growth is controlled in both directions, and then use a coupling stopped when the walks meet.

\begin{lemma}[Two-sided good scales]\label{lem:twosided}
Suppose $V(s)\le C(1+s)^N$. Fix $M>16(N+1)$. There are arbitrarily large dyadic radii $r=2^k$ such that
\begin{equation}\label{eq:twosided}
\frac{V(2^j)}{V(r)}\le 2^{M(j-k)}\quad(j\ge k),\qquad
\frac{V(r)}{V(2^j)}\le 2^{M(k-j)}\quad(0\le j\le k).
\end{equation}
In particular, at these radii $r,$
\begin{equation}\label{eq:relative-vol}
\frac{V(R)}{V(s)}\le C_M\left(\frac{\max\{R,r\}}{s}\right)^M,
\qquad 1\le s\le r,\quad R\ge s.
\end{equation}
The constant $C_M$ does not depend on the multiplicative constant $C$ in the volume bound.
\end{lemma}
\begin{proof}
Put $v_j=\log_2 V(2^j)$. The sequence is nondecreasing and $v_j-v_0\le C_1+Nj$ for a fixed $C_1$. Call an index $k$ forward bad if $v_j-v_k>M(j-k)$ for some $j>k$, and backward bad if $v_k-v_i>M(k-i)$ for some $0\le i<k$.

Fix a large integer $m$. For $0\le k\le m$, a forward bad index cannot have a witness $j>2m$: indeed $j-k>j/2$ and $v_j-v_k\le C_1+Nj$, so the inequality fails for sufficiently large $m$. Starting with the smallest forward bad index in $[0,m]$, choose one witnessing interval $[k,j)$, remove the bad indices in that interval. Repeat the process in $[0,m].$ The chosen intervals are disjoint and lie in $[0,2m)$. Each contains at most $j-k$ bad indices and satisfies $M(j-k)<v_j-v_k$. Thus the number of forward bad indices is at most $(v_{2m}-v_0)/M$. 
For backward bad indices, start with the largest one and use intervals $(i,k]$; the same argument gives the same bound.
Consequently the total number of bad indices in $[0,m]$ is at most $2(C_1+2Nm)/M$. For all sufficiently large $m$ at least half of the indices are good. This proves the existence of arbitrarily large $k$ satisfying \eqref{eq:twosided}.

For real $1\le s\le r$ and $R\ge s$, let $s_0=2^{\lfloor\log_2 s\rfloor}$ and $R_1=2^{\lceil\log_2\max\{R,r\}\rceil}$. Then $s/2<s_0\le s\le r\le R_1<2\max\{R,r\}$ (with the evident inequalities at dyadic endpoints). By monotonicity and \eqref{eq:twosided},
\[
 \frac{V(R)}{V(s)}\le\frac{V(R_1)}{V(r)}\frac{V(r)}{V(s_0)}
 \le (R_1/r)^M(r/s_0)^M\le 2^{2M}(\max\{R,r\}/s)^M.
\]
This proves \eqref{eq:relative-vol}.
\end{proof}

\subsection{Radial displacement before coupling}
Fix a radius $r=2^k\ge2$ from Lemma \ref{lem:twosided}. Write $J=2k$, $T=r^2$, and
\[
t_j=T2^{-j},\qquad a_j=br2^{-j/4},\qquad 0\le j\le J,
\]
where $b\ge8$ is a numerical parameter. Thus $t_J=1$. We will first control upward changes in the distance from $o$, uniformly in the starting vertex.

\begin{lemma}[Radial increments]\label{lem:increments}
There are $c,C>0$ depending only on $D,M$ such that, for every $0\le j\le J$ and $b\ge8$,
\begin{equation}\label{eq:increment}
\sup_{z\in V}\PP_z\bigl(d(o,X_{t_j})-d(o,z)>a_j\bigr)
\le C\exp(-cb2^{j/4}).
\end{equation}
\end{lemma}
\begin{proof}
Set $s_j=\sqrt{t_j}=r2^{-j/2}\ge1$. Couple the walk from $z$ with a walk $Y$ whose initial law is $\nu_j=m\ind_{B(o,s_j)}/V(s_j)$, using the basic coupling constructed after Lemma~\ref{lem:base}. The initial distance is at most $d(o,z)+s_j$. Since $a_j/s_j=b2^{j/4}\ge8$, if neither event on the right below occurs, then $d(o,X_{t_j})\le d(o,Y_{t_j})+d_{t_j}\le a_j/2+d(o,z)+s_j+a_j/4\le d(o,z)+a_j$. Thus the triangle inequality gives
\[
\PP_z(d(o,X_{t_j})-d(o,z)>a_j)
\le\PP_{\nu_j}(d(o,Y_{t_j})>a_j/2)
+\PP^0(d_{t_j}-d_0>a_j/4).
\]
By \eqref{eq:dtail}, the second term is at most $\exp[-c\min(a_j^2/t_j,a_j)]$. Here $a_j^2/t_j=b^2 2^{j/2}$ and $a_j=b2^{j/4}s_j\ge b2^{j/4}$, so this term is at most $\exp(-cb2^{j/4})$.

For the first term, partition $\{z\in V:d(o,z)>a_j/2\}$ into the annuli
\[
A_\ell=\{z\in V:2^{\ell-1}a_j<d(o,z)\le2^\ell a_j\},\qquad \ell\ge0.
\]
Their distances from $B(o,s_j)$ are at least $2^\ell a_j/4$. By \eqref{eq:dg},
\[
\PP_{\nu_j}(Y_{t_j}\in A_\ell)
\le \sqrt{\frac{V(2^\ell a_j)}{V(s_j)}}
\exp[-c\min(2^{2\ell}a_j^2/t_j,2^\ell a_j)].
\]
The minimum is at least $2^\ell b2^{j/4}$. By \eqref{eq:relative-vol}, and using $r/s_j=2^{j/2}$ and $2^\ell a_j/s_j=2^\ell b2^{j/4}$, the square-root factor is at most
\[
C_M(2^\ell b)^{M/2}2^{Mj/4}
\le C_M(2^\ell b2^{j/4})^M.
\]
To sum, put $w=b2^{j/4}\ge8$. For each $\ell$ the product of the polynomial factor and the exponential is at most $C\exp(-c'2^\ell w)$, since $z^M e^{-cz/2}$ is bounded for $z\ge0$. Also $2^\ell\ge1+\ell$, so the sum is at most $C e^{-c'w}/(1-e^{-c'w})\le C' e^{-c'w}$. This proves \eqref{eq:increment}.
\end{proof}

\begin{lemma}[Maximal radial increments]\label{lem:maxincrement}
There are constants $A_0,C,c>0$, depending only on $D,M$, such that for $0\le j\le J$ and $b\ge8$,
\begin{equation}\label{eq:maxincrement}
\sup_{z\in V}\PP_z\left(\sup_{0\le s\le t_j}(d(o,X_s)-d(o,z))>A_0 a_j\right)
\le C\exp(-cb2^{j/4}).
\end{equation}
\end{lemma}
\begin{proof}
{For $j\le i\le J$ and $0\le\ell<2^{i-j}$, set
\[
 E_{i,\ell}=\{d(o,X_{(\ell+1)t_i})-d(o,X_{\ell t_i})>a_i\}.
\]}
By the Markov property and \eqref{eq:increment}, {$\PP_z(E_{i,\ell})\le Ce^{-cb2^{i/4}}$. Let $F_\ell=\{N_\ell>a_J\}$ for $0\le\ell<t_j$, where $N_\ell$ counts jumps in $(\ell,\ell+1]$. Since $N_\ell$ is Poisson with mean one, the exponential Markov inequality gives $\PP_z(F_\ell)\le e^{e-1-a_J}$. Set
\[
 E=\bigcup_{i,\ell}E_{i,\ell}\ \cup\ \bigcup_\ell F_\ell.
\]
The union bound gives}
\[
\begin{aligned}
 {\PP_z(E)}&\le C\sum_{i=j}^J2^{i-j}e^{-cb2^{i/4}}{+2^{J-j}e^{e-1-a_J}}\\
 &\le C'e^{-c'b2^{j/4}}.
\end{aligned}
\]
{Since $a_J=b2^{J/4}$, the second term is absorbed into the $i=J$ summand after taking $c\le1$ and increasing $C$.} For the last inequality put $w=b2^{j/4}$ and $k=i-j$. {For $w\ge8$, we have $2^ke^{-cw2^{k/4}}\le e^{-cw/2}2^ke^{-4c2^{k/4}}$, and the series $\sum_{k\ge0}2^ke^{-4c2^{k/4}}$ converges.}

{Then, we show that on $E^c$ the radial increase is at most $A_0a_j$ for every $s\in[0,t_j]$. We split at $\lfloor s\rfloor$, using the grid interval bounds up to that point and the jump count for the remainder. For the first part, set
\[
 s_{j-1}=0,\qquad s_i=t_i\left\lfloor\frac{s}{t_i}\right\rfloor\quad(j\le i\le J).
\]
For $i>j$, $s_{i-1}$ is a multiple of $t_i$ and $0\le s-s_{i-1}<2t_i$, so $s_i-s_{i-1}\in\{0,t_i\}$. This also holds for $i=j$ since $0\le s\le t_j$. Each nonzero step is therefore a grid interval at scale $i$, with radial increment at most $a_i$. Since $s_J=\lfloor s\rfloor$, the remainder $(s_J,s]$ is empty or has at most $a_J$ jumps by the unit interval bound. Each jump increases the distance by at most one. Thus}
\[
\begin{aligned}
 d(o,X_s)-d(o,X_0)&=\sum_{i=j}^J\bigl[d(o,X_{s_i})-d(o,X_{s_{i-1}})\bigr]\\
 &\quad+\bigl[d(o,X_s)-d(o,X_{s_J})\bigr]\\
 &\le\sum_{i=j}^Ja_i+a_J\le A_0a_j,
\end{aligned}
\]
where one may take $A_0=1+(1-2^{-1/4})^{-1}$. {Since $s$ was arbitrary, the event in \eqref{eq:maxincrement} is contained in $E$. The bound on $\PP_z(E)$ is uniform in $z$.}
\end{proof}

\begin{lemma}[Exit before meeting]\label{lem:exitmeet}
There are constants $A,C>0$ depending only on $D,M$ such that the following holds. If $r\ge2$ satisfies \eqref{eq:twosided}, and $x\sim y$ both belong to $B(o,r)$, then the basic coupling with meeting time $\tau$ satisfies
\begin{equation}\label{eq:exitmeet}
\PP^0_{x,y}\left(\sup_{0\le s\le T\wedge\tau}
\max\{d(o,X_s),d(o,Y_s)\}\ge \lceil Ar\rceil\right)\le \frac{C}{r},\qquad T=r^2.
\end{equation}
\end{lemma}
\begin{proof}
{
Fix $b=8$. Partition $[0,T]$ into the unit interval $[0,1]$ and the intervals $[t_{j+1},t_j]$, $j=0,\ldots,J-1$.

Let $E_\ast$ be the event that either walk makes more than $a_J$ jumps on $[0,1]$. For each $j$, let $E_j$ be the event that, at some time in $[t_{j+1},t_j]$, the radial distance of either walk exceeds its value at time $t_{j+1}$ by more than $A_0a_{j+1}$. Since we only need to control the radial increases up to the meeting time, set
\[
 F_j=E_j\cap\{\tau>t_{j+1}\}.
\]
Outside $E_\ast\cup\bigcup_{j=0}^{J-1}F_j$, summing the radial increases over the successive intervals up to any time $s\le T\wedge\tau$ gives
\begin{align*}
 \max\{d(o,X_s),d(o,Y_s)\}
 &\le r+a_J+A_0\sum_{j=1}^J a_j\\
 &\le (1+C_2)r,
\end{align*}
where $C_2$ is an absolute constant, since $a_J=8\sqrt r$ and $a_j=8r2^{-j/4}$. Choose $A>1+C_2$. Then either walk can reach distance $\lceil Ar\rceil$ by time $T\wedge\tau$ only if at least one of $E_\ast,F_0,\ldots,F_{J-1}$ occurs. The union bound gives
\[
 \PP^0_{x,y}\left(
 \sup_{0\le s\le T\wedge\tau}\max\{d(o,X_s),d(o,Y_s)\}
 \ge\lceil Ar\rceil\right)
 \le \PP^0(E_\ast)+\sum_{j=0}^{J-1}\PP^0(F_j).
\]

Each walk has jump rate one, so the exponential Markov inequality for its jump count on $[0,1]$ gives
\[
 \PP^0(E_\ast)\le 2\exp(e-1-a_J)\le \frac Cr.
\]
Since $t_j-t_{j+1}=t_{j+1}$, the Markov property and Lemma~\ref{lem:maxincrement} give
\[
 \PP^0(E_j\mid\mathcal F_{t_{j+1}})\le Ce^{-c2^{(j+1)/4}}.
\]
The event $\{\tau>t_{j+1}\}$ is $\mathcal F_{t_{j+1}}$-measurable. Conditioning on $\mathcal F_{t_{j+1}}$ gives
\begin{align*}
 \PP^0(F_j)
 &=\E^0\left[\ind_{\{\tau>t_{j+1}\}}
       \PP^0(E_j\mid\mathcal F_{t_{j+1}})\right]\\
 &\le Ce^{-c2^{(j+1)/4}}\PP^0(\tau>t_{j+1})\\
 &\le \frac Cr\,2^{(j+1)/2}e^{-c2^{(j+1)/4}},
\end{align*}
where the last inequality uses Lemma~\ref{lem:tv} and $d(x,y)=1$. Combining the bounds gives
\[
 \PP^0(E_\ast)+\sum_{j=0}^{J-1}\PP^0(F_j)
 \le \frac Cr\left(1+\sum_{j=1}^\infty 2^{j/2}e^{-c2^{j/4}}\right)
 \le \frac{C'}r.
\]
This proves \eqref{eq:exitmeet}.}
\end{proof}

\subsection{A local gradient estimate and the sublinear Liouville theorem}
\begin{theorem}[Gradient estimate at two-sided good scales]\label{thm:goodgradient}
There exist constants $A,C>0$ depending only on $D,N$ with the following property. Every center $o$ has arbitrarily large dyadic radii $r$ such that, for every function $h$ harmonic in $B(o,\lceil Ar\rceil-1)$,
\begin{equation}\label{eq:goodgradient}
\sup_{\substack{x\sim y\\ x,y\in B(o,r)}}|h(x)-h(y)|
\le \frac{C}{r}\operatorname{osc}_{B(o,\lceil Ar\rceil)}h.
\end{equation}
Here $h$ is only required to be defined on $B(o,\lceil Ar\rceil)$, and $\operatorname{osc}_B h=\max_B h-\min_B h$.
\end{theorem}
\begin{proof}
Fix $M>16(N+1)$ and a radius supplied by Lemma \ref{lem:twosided}. For adjacent $x,y\in B(o,r)$, start the basic coupling and let $\sigma$ be the minimum of $T=r^2$, its meeting time $\tau$, and the first time either walk reaches distance $\lceil Ar\rceil$ from $o$, with $A$ as in Lemma \ref{lem:exitmeet}. Extend $h$ arbitrarily to a bounded function on $V$ (for example, by zero outside its finite domain). The generator applied to $F(x',y')=h(x')-h(y')$ is $Lh(x')-Lh(y')$, which is zero at every state visited strictly before $\sigma$. %
Dynkin's formula for the bounded function $F(u,v)=h(u)-h(v)$ gives
\[
 \E^0 F(X_\sigma,Y_\sigma)-F(x,y)
 =\E^0\int_0^\sigma (Lh(X_s)-Lh(Y_s))\,\mathrm ds=0.
\]
Consequently
\[
h(x)-h(y)=\E^0_{x,y}[h(X_\sigma)-h(Y_\sigma)].
\]
Both stopped positions lie in $B(o,\lceil Ar\rceil)$ because each jump has length at most one. If the walks have met, the difference is zero. By Lemma \ref{lem:exitmeet} and the meeting-time bound from Lemma \ref{lem:tv},
\[
\PP^0_{x,y}(X_\sigma\ne Y_\sigma)
\le \PP^0_{x,y}(\tau>T)+\frac{C}{r}
\le \frac{C'}{r}.
\]
Multiplication by the oscillation proves \eqref{eq:goodgradient}.
\end{proof}

\begin{proof}[Proof of Theorem \ref{thm:sublinear}]
Set
\[
\ell(h)=\limsup_{d(o,z)\to\infty}\frac{|h(z)|}{d(o,z)}.
\]
This number is independent of the base vertex, since $|d(o,z)-d(x,z)|\le d(o,x)$ and hence $d(o,z)/d(x,z)\to1$ as $z$ tends to infinity. Suppose $h$ is globally harmonic and $\ell(h)<\infty$. For every adjacent pair $x,y$, apply Theorem \ref{thm:goodgradient} with center $x$ and let its good radii tend to infinity. For each $\varepsilon>0$, the definition of $\ell(h)$ implies $|h(z)|\le C_{h,x,\varepsilon}+(\ell(h)+\varepsilon)d(x,z)$ for all $z$. Thus
\[
\limsup_{r\to\infty}\frac{\operatorname{osc}_{B(x,\lceil Ar\rceil)}h}{r}
\le 2A(\ell(h)+\varepsilon).
\]
Taking $\varepsilon\to0$ gives $|h(y)-h(x)|\le C_{D,N}\ell(h)$, with a constant independent of the edge. In particular, if $h$ has sublinear growth, then $\ell(h)=0$ and $h$ is constant by connectedness.
\end{proof}

\section{Harmonic functions of polynomial growth}\label{sec:polynomial}

Every globally harmonic function of polynomial growth satisfies
\begin{equation}\label{eq:harmonic}
P_t h=h,\qquad t\ge0.
\end{equation}
Indeed, $P^n h=h$ for every integer $n\ge0$, by induction. After $n$ jumps the distance from the initial vertex is at most $n$, so polynomial growth ensures absolute convergence of the Poisson series defining $P_t h$.

\subsection{A weighted mean value inequality}
This is the main step in the finite-dimensionality proof. We do not assume volume doubling at every scale. Fix $M\ge1$. Call an integer $r\ge1$ a good scale if
\begin{equation}\label{eq:goodvol}
V(ur)\le u^M V(r),\qquad u\ge1.
\end{equation}
Here $V$ is the volume with respect to the degree measure. In the next section we choose a scale satisfying both \eqref{eq:goodvol} and a bound on the growth of a Gram determinant.

For $p>2a+N$, define the weighted squared norm
\begin{equation}\label{eq:norm}
Q_r(h)=\frac1{V(r)}\sum_{z\in V}m(z)h(z)^2(1+d(o,z)/r)^{-p}.
\end{equation}
The quadratic form is finite for every $h\in\HH_a$. Indeed, for $r\ge1$ and $2^jr<d(o,z)\le2^{j+1}r$, the product of the weight and $h(z)^2$ is at most $C_h^2 C_a r^{2a}2^{j(2a-p)}$. The measure of this annulus is at most $C_D'(2^jr)^N$ by \eqref{eq:volume}. The series over $j\ge0$ converges because $p>2a+N.$

\begin{lemma}[Tail estimate at a good scale]\label{lem:goodtail}
Suppose \eqref{eq:goodvol} holds and $r\ge2$. For $x\in V$, set $s=1+d(o,x)/r$, $u=\log(2+s)$ and $T=s^2r^2/u$. There exist constants $C,c>0$ and $L_0\ge4$, depending only on $M,D$, such that for all $L\ge L_0$,
\begin{equation}\label{eq:goodtail}
\PP_x(d(o,X_T)>Lsr)\le C(Ls)^{M/2}e^{-cLu}.
\end{equation}
Consequently, for any fixed $b>0$ and $\eta>0$, one can choose $L=L(D,M,b,\eta)$ so that, uniformly in $x$ {and in all good scales $r\ge2$},
\begin{equation}\label{eq:momenttail}
\E_x[(1+d(o,X_T)/r)^b\ind_{\{d(o,X_T)>Lsr\}}]\le\eta s^b.
\end{equation}
\end{lemma}
\begin{proof}
Let $\nu(y)=m(y)\ind_{B(o,r)}(y)/V(r)$. Use the basic coupling with $X_0=x$ and $Y_0$ distributed according to $\nu$. The initial distance satisfies $d_0\le sr$. If both distances on the right below are at most $Lsr/2$, then $d(o,X_T)\le d(o,Y_T)+d_T\le Lsr$. Hence
\begin{equation}\label{eq:split}
\PP_x(d(o,X_T)>Lsr)\le\PP_\nu(d(o,Y_T)>Lsr/2)+\PP^0(d_T>Lsr/2).
\end{equation}
{Since $d_0\le sr$ and $L\ge4$, we have $Lsr/2-d_0\ge Lsr/4$. By \eqref{eq:dtail},
\[
\begin{aligned}
\PP^0(d_T>Lsr/2)
&\le \PP^0(d_T-d_0>Lsr/4)\\
&\le \exp[-c\min\{L^2u,Lsr\}]
\le e^{-c'Lu}.
\end{aligned}
\]
Here $s^2r^2/T=u$ and $sr\ge u$ for $s\ge1$ and $r\ge2$.} For the first term, split into annuli of inner radius $2^jLsr/2$. Write $B_j=\{z:2^jLsr/2<d(o,z)\le2^{j+1}Lsr/2\},\ j\geq 0.$ For $L\ge8$, the distance from $B(o,r)$ to $B_j$ is at least $c_0 2^jLsr$. {Using the definition of $\nu$ and then} \eqref{eq:dg} and \eqref{eq:goodvol},
\begin{align*}
\PP_\nu(Y_T\in B_j)
&{=\frac1{V(r)}\langle\ind_{B(o,r)},P_T\ind_{B_j}\rangle_m}\\
&\le\sqrt{\frac{m(B_j)}{V(r)}}
\exp[-c\min((2^jLsr)^2/T,2^jLsr)]\\
&\le (2^jLs)^{M/2}e^{-c'2^jLu}.
\end{align*}
For $u\ge\log3$ and $L\ge8$, the series $\sum_{j\ge0}2^{jM/2}\exp(-c'2^jLu)$ is at most $C\exp(-c'Lu/2)$: factor out the latter exponential and bound the remaining series by its value at $Lu=8\log3$. Summing over $j$ and using \eqref{eq:split} proves \eqref{eq:goodtail}, after adjusting the constants. 

{For \eqref{eq:momenttail}, let $A_j=\{z:2^jLsr<d(o,z)\le2^{j+1}Lsr\}$ for $j\ge0$. On $A_j$ the weight is at most $C_b(2^jLs)^b$. Summing over the annuli and applying \eqref{eq:goodtail} with $2^jL$ gives
\[
\begin{aligned}
&\E_x[(1+d(o,X_T)/r)^b\ind_{\{d(o,X_T)>Lsr\}}]\\
&\qquad\le C_b\sum_{j\ge0}(2^jLs)^b\PP_x(d(o,X_T)>2^jLsr)\\
&\qquad\le C_b\sum_{j\ge0}(2^jLs)^{b+M/2}e^{-c2^jLu}.
\end{aligned}
\]
Divide by $s^b$.}
Since $s^{M/2}\le e^{Mu/2}$ and $u\ge\log3$, for $L\ge M/c$ we have $-c2^jLu+Mu/2\le-(c/2)2^jLu$. The remaining polynomial factor $(2^jL)^{b+M/2}$ can be absorbed into half of this exponential with a constant independent of $s,j,L$. {The normalized tail is thus at most $C\sum_{j\ge0}e^{-\alpha 2^jL}$, where $\alpha=c\log3/4$. This tends to zero as $L\to\infty$ by $2^j\ge1+j$.} This proves \eqref{eq:momenttail}.
\end{proof}

\begin{theorem}[Weighted mean value inequality]\label{thm:weighted}
Fix $a,N,D,M,p$ with $p>2a+N$. There exist $b>a$, $r_0$ and $C_*>0$, depending only on these parameters, such that for every integer good scale $r\ge r_0$ and every $h\in\HH_a(G)$,
\begin{equation}\label{eq:weighted}
|h(x)|\le C_*(1+d(o,x)/r)^b Q_r(h)^{1/2},\qquad x\in V.
\end{equation}
In particular, $|h(x)|^2\le C_*^2 2^{2b}Q_r(h)$ when $x\in B(o,r)$. The constants do not depend on $h,r,o$ or on the multiplicative constant in the polynomial volume bound.
\end{theorem}
\begin{proof}
First choose $A\ge1$, depending only on the coupling constants, so that $c_1A^2-C_1A\ge1$, where $c_1,C_1$ are from \eqref{eq:meeting}. Then choose
\begin{equation}\label{eq:bchoice}
b>\max\{a,(p+DA^2)/2\}.
\end{equation}

Set
\[
H=\max_{z\in V}\frac{|h(z)|}{(1+d(o,z)/r)^b}.
\]
Since $b>a$, the quotient tends to zero as $d(o,z)\to\infty$ for fixed $r$. Suppose that $h\not\equiv 0,$ 
 then the maximum is attained at some vertex $x$, and $0<H<\infty$. Put $s=1+d(o,x)/r$, $u=\log(2+s)$ and $T=s^2r^2/u$. Then $|h(x)|=Hs^b$. Choose $L$ large enough that Lemma \ref{lem:goodtail} gives \eqref{eq:momenttail} with $\eta=1/8$. Thus
\begin{equation}\label{eq:htail}
\E_x[|h(X_T)|\ind_{\{d(o,X_T)>Lsr\}}]\le Hs^b/8.
\end{equation}

Use the controlled coupling with $X_0=x$ and $Y_0$ distributed according to $\nu=m\ind_{B(o,r)}/V(r)$. For every initial $y\in B(o,r)$ we have $d_0\le sr$. {The choice of $A$ gives $2c_1A-C_1>0$. Choose $B>0$ so that $(L+1)^b e^{-(2c_1A-C_1)B}\le\tfrac18$ and set
\[
 \lambda=\frac{Au+B}{sr}.
\]
Since $u/s$ and $1/s$ are bounded for $s\ge1$, we can choose $r_0\ge2$ so that $\lambda\le1$ whenever $r\ge r_0$. Now $\lambda d_0\le Au+B$ and $\lambda^2T=A^2u+2AB+B^2/u$, so
\[
\begin{aligned}
 C_1\lambda d_0-c_1\lambda^2T
 &\le -(c_1A^2-C_1A)u-(2c_1A-C_1)B-c_1B^2/u\\
 &\le -u-(2c_1A-C_1)B.
\end{aligned}
\]
On $\{d(o,X_T)\le Lsr\}$, the definition of $H$ gives
\[
 |h(X_T)|\le H(1+Ls)^b\le H(L+1)^bs^b.
\]
By \eqref{eq:meeting}, $\PP^\lambda(\tau>T)\le e^{-u-(2c_1A-C_1)B}$ uniformly in the initial $y$. Combining these bounds and using the choice of $B$ gives}
\begin{equation}\label{eq:failure}
\E^\lambda[|h(X_T)|\ind_{\{\tau>T,\ d(o,X_T)\le Lsr\}}]
{\le H(L+1)^bs^b e^{-u-(2c_1A-C_1)B}}\le Hs^b/8.
\end{equation}

The first marginal under the controlled law is unchanged, so \eqref{eq:harmonic} gives $\E^\lambda h(X_T)=h(x)$. Although $h$ may change sign, $\E^\lambda|h(X_T)|\ge|\E^\lambda h(X_T)|=Hs^b$. {Set $E=\{\tau\le T,d(o,X_T)\le Lsr\}$. Since the first marginal is unchanged, \eqref{eq:htail} holds under the controlled law. Using \eqref{eq:htail} and \eqref{eq:failure} for the two parts of $E^c$ gives
\[
 \E^\lambda[|h(X_T)|\ind_E]
 \ge \E^\lambda|h(X_T)|-\tfrac18Hs^b-\tfrac18Hs^b
 \ge\tfrac34 Hs^b.
\]}
On $E$ the two walks have met and $X_T=Y_T$. {Using the change of measure following Lemma~\ref{lem:likelihood} for the common initial law, and Cauchy--Schwarz in the last step, we obtain}
\begin{align*}
\tfrac34 Hs^b
&{\le \E^\lambda[|h(X_T)|\ind_E]}\\
&{= \E^\lambda[|h(Y_T)|\ind_E]}\\
&{= \E^0[Z_T|h(Y_T)|\ind_E]}\\
&\le \E^0[Z_T|h(Y_T)|\ind_{\{d(o,Y_T)\le Lsr\}}]\\
&\le e^{D\lambda^2T/2}\left(\E^0[|h(Y_T)|^2\ind_{\{d(o,Y_T)\le Lsr\}}]\right)^{1/2}.
\end{align*}
{Under the basic law, $\nu(y)\le m(y)/V(r)$, reversibility and conservativeness give
\[
\begin{aligned}
\PP^0(Y_T=z)
 &=\sum_y\nu(y)p_T(y,z)
 \le\frac1{V(r)}\sum_y m(y)p_T(y,z)\\
 &=\frac{m(z)}{V(r)}\sum_y p_T(z,y)
 =\frac{m(z)}{V(r)}.
\end{aligned}
\]}
It follows that
\begin{align*}
\E^0[|h(Y_T)|^2\ind_{\{d(o,Y_T)\le Lsr\}}]
&\le\frac1{V(r)}\sum_{z\in B(o,Lsr)}m(z)h(z)^2\\
&\le (1+Ls)^p Q_r(h)\le (L+1)^ps^p Q_r(h).
\end{align*}
Consequently,
\begin{equation}\label{eq:key}
H\le C_L e^{D\lambda^2T/2}s^{p/2-b}Q_r(h)^{1/2}.
\end{equation}
{Since $u\ge\log3$, we have $\lambda^2T\le A^2u+2AB+B^2/\log3$. Substituting into \eqref{eq:key} and using $2+s\le3s$ gives
\[
 H\le C(2+s)^{DA^2/2}s^{p/2-b}Q_r(h)^{1/2}
 \le C_*Q_r(h)^{1/2}
\]
by \eqref{eq:bchoice}.} The definition of $H$ now proves \eqref{eq:weighted}.
\end{proof}

\subsection{Proof of finite dimensionality}
\begin{proof}[Proof of Theorem \ref{thm:finite}]
Let $K$ be any $k$-dimensional subspace of $\HH_a(G)$. We seek a bound independent of $K$ and $k$. Fix $M>2a+2N$ with $M\ge1$, then choose $p>\max\{2a+N,2M+2\}$. Define an inner product on $K$ by
\[
S_r(h,g)=\sum_z m(z)h(z)g(z)(1+d(o,z)/r)^{-p}.
\]
Its quadratic form satisfies $Q_r(h)=S_r(h,h)/V(r)$. Fix a  basis $f_1,\ldots,f_k$ of $K$ and let $J(r)=\det(S_r(f_i,f_j))_{i,j=1}^k>0$ be its Gram determinant. As the weight increases with $r$, the forms $S_r$ increase in the positive semidefinite order. To see that $J(r)$ is nondecreasing, for $s\ge r$ let $A$ and $B$ be the Gram matrices for $S_r,S_s$ in the fixed basis. They are positive definite, and $B-A$ is positive semidefinite. All eigenvalues of $A^{-1/2}BA^{-1/2}$ are at least one, so $\det B/\det A\ge1$.

For fixed $h\in K$, use the polynomial growth bound and sum over $B(o,r)$ and the annuli $\{z\in V:2^jr<d(o,z)\le2^{j+1}r\}$ to obtain
\[
S_r(h,h)\le C_h' r^{2a+N}\left(1+\sum_{j\ge0}2^{-j(p-2a-N)}\right)
\le C_h''r^{2a+N},\qquad r\ge1.
\]
Hadamard's inequality gives $J(r)\le C_Kr^{k(2a+N)}$. Set
\[
F(r)=V(r)^kJ(r),\qquad F(r)\le C_K' r^{k(2a+2N)}.
\]
Since $M>2a+2N$, the sequence $F(n)/n^{kM}$ tends to zero as the positive integer $n$ tends to infinity. For any prescribed integer lower bound $r_0$, this positive sequence attains its maximum over $n\ge r_0$. Choose a maximizing integer $r\ge r_0$. For every integer $n\ge r$,
\[
\frac{V(n)^k}{V(r)^k}\cdot\frac{J(n)}{J(r)}\le(n/r)^{kM}.
\]
Both ratios on the left are at least one by monotonicity. Dropping either factor and taking the $k$th root for the volume ratio gives separately
\begin{equation}\label{eq:both}
V(n)/V(r)\le(n/r)^M,\qquad J(n)/J(r)\le(n/r)^{kM}.
\end{equation}
For real $u\ge1$, take $n=\lfloor ur\rfloor\ge r$. Since graph distances are integers, $V(ur)=V(n)$ and $(n/r)^M\le u^M$, which gives \eqref{eq:goodvol}. In particular, Theorem \ref{thm:weighted} applies, provided the initial $r_0$ is large enough. The second inequality gives $J(2r)/J(r)\le2^{kM}$.

Let $\lambda_1,\ldots,\lambda_k$ be the generalized eigenvalues of $S_{2r}$ relative to $S_r$. By monotonicity, $\lambda_i\ge1$, and
\[
\prod_{i=1}^k\lambda_i=J(2r)/J(r)\le2^{kM}.
\]
If more than $k/2$ eigenvalues exceeded $2^{2M}$, their product alone would exceed $2^{kM}$, while the other factors are at least one. Thus at least $k/2$ eigenvalues are at most $2^{2M}$. Choose an $S_r$-orthonormal eigenbasis for the self-adjoint operator determined by $S_{2r}(h,g)=S_r(Ah,g)$. Let $K'$ be the subspace spanned by the corresponding eigenvectors, with $\ell=\dim K'\ge k/2$. Every $h\in K'$ satisfies
\begin{equation}\label{eq:goodsub}
S_{2r}(h,h)\le2^{2M}S_r(h,h).
\end{equation}

We next show that much of the weighted mass lies in a ball. Writing $v=d(o,z)/r$, the ratio of the weights is
\[
\frac{(1+d(o,z)/(2r))^{-p}}{(1+d(o,z)/r)^{-p}}
=\left(\frac{1+v}{1+v/2}\right)^p\longrightarrow 2^p\quad(v\to\infty).
\]
Since $p>2M+2$, choose $L_1\ge1$, depending only on $p,M$, so that this ratio is at least $2^{2M+1}$ when $v>L_1$. Multiplying the resulting weight inequality by $m(z)h(z)^2$ and summing, we obtain, for $h\in K'$,
\begin{align*}
\sum_{d(o,z)>L_1r}m(z)h(z)^2(1+d(o,z)/r)^{-p}
&\le 2^{-2M-1} S_{2r}(h,h)\\
&\le \tfrac12 S_r(h,h),
\end{align*}
where the last step uses \eqref{eq:goodsub}.
In other words, at least half of the weighted mass lies in $B(o,L_1r)$.

Take an orthonormal basis $h_1,\ldots,h_\ell$ of $K'$ with respect to $S_r/V(r)$, so that $Q_r(h_i)=1$. For every $\xi\in\mathbb R^\ell$ with $\sum_i\xi_i^2=1$, the function $h=\sum_i\xi_ih_i$ satisfies $Q_r(h)=1$. Apply \eqref{eq:weighted} and take the supremum over such $\xi$. The Euclidean duality identity $\sup_{\|\xi\|_2=1}|\sum_i\xi_i h_i(z)|^2=\sum_i h_i(z)^2$ (with equality by choosing the normalized vector of values if nonzero) gives the pointwise trace bound
\begin{equation}\label{eq:pointtrace}
\sum_{i=1}^{\ell}h_i(z)^2\le C_*^2(1+d(o,z)/r)^{2b}.
\end{equation}
Combining the lower bound on the mass inside the ball, \eqref{eq:pointtrace} and \eqref{eq:goodvol}, we get
\begin{align*}
\frac{\ell}{2}
&\le\frac1{V(r)}\sum_{z\in B(o,L_1r)}m(z)(1+d(o,z)/r)^{-p}\sum_{i=1}^{\ell}h_i(z)^2\\
&\le C_*^2(1+L_1)^{2b}\frac{V(L_1r)}{V(r)}\\
&\le C_*^2(1+L_1)^{2b}L_1^M.
\end{align*}
Consequently,
\begin{equation}\label{eq:dim}
k\le 4C_*^2(1+L_1)^{2b}L_1^M=:C_{\mathrm{dim}}(D,N,a)<\infty.
\end{equation}
All constants depend only on $D,N,a$, since $M,p$ can be fixed in terms of $N,a$. They do not depend on $K,k,r$. As every finite-dimensional subspace satisfies the same dimension bound, $\HH_a(G)$ is finite-dimensional.
\end{proof}

\par\medskip
\noindent\textbf{Acknowledgements.}
S. Bai is supported by NSFC grant no.~12301434. B. Hua is supported by NSFC grant no.~12371056. 

\par\medskip
\noindent\textbf{Statement of AI Use.}
ChatGPT (OpenAI) was used under the direction of the authors to assist with exploring relevant research topics, English-language editing, and LaTeX formatting. The authors developed the mathematical ideas and results and take full responsibility for the content of the manuscript.

\bibliographystyle{amsplain}
\bibliography{references}

\end{document}